\documentclass{article}
\usepackage[margin=1in]{geometry}

\usepackage{amsmath,amssymb,amsthm}
\usepackage{graphicx}
\usepackage{placeins}
\usepackage{tikz}
\usetikzlibrary{arrows.meta,positioning}
\usepackage{url}
\usepackage[authoryear,round]{natbib}
\usepackage[hidelinks]{hyperref}

\newtheorem{theorem}{Theorem}
\newtheorem{lemma}{Lemma}
\newtheorem{proposition}{Proposition}
\newenvironment{keywords}{\par\noindent\textit{Keywords:}\ }{\par}

\numberwithin{equation}{section}
\graphicspath{{./figures/}}

\title{An improved dimensional growth rate for empirical likelihood}

\author{X. SHEN\\
School of Mathematical Sciences, Soochow University, Suzhou, China\\
\texttt{xyshenxyshen@stu.suda.edu.cn}\\[1em]
L. XU\\
School of Mathematical Sciences, Soochow University, Suzhou, China\\
\texttt{lbxu@suda.edu.cn}}
\date{}

\begin{document}

\maketitle

\begin{abstract}
The asymptotic normality of the empirical log likelihood ratio statistic has been studied in high-dimensional settings where the dimension \(p\) increases with the sample size \(n\), subject to \(p<n\).
However, existing results generally impose dimensional growth conditions no weaker than \(p=o(n^{1/2})\).
In this paper, we establish a Gaussian limit for the standardized empirical log likelihood ratio statistic under uniform directional sub-Gaussianity and other regularity conditions, allowing \(p=o\{n^{2/3}/(\log n)^{2/3}\}\). This result permits faster dimensional growth than the rates obtained by \citet{ChenPengQin2009} under their assumptions, approaching the \(n^{2/3}\) regime established by \citet{Portnoy1988} for parametric likelihood ratio statistics. Simulation studies based on logistic regression illustrate the finite-sample accuracy of the Gaussian approximation.
\end{abstract}


\section{Introduction}\label{sec:introduction}
The foundational work on empirical likelihood (EL) by \citeauthor{Owen1988} (\citeyear{Owen1988}, \citeyear{Owen1990}) established a Wilks-type \(\chi^2\) limit for the empirical log-likelihood ratio statistic in the classical setting of fixed dimension 
$p$ and sample size $n$ tending to infinity.
Subsequently, \citet{QinLawless1994} extended empirical likelihood to parameters defined by general estimating equations, establishing the same type of
\(\chi^2\) limit. 

In the high-dimensional setting where \(p\) grows with \(n\), several studies have established Gaussian limits for the standardized empirical log-likelihood ratio statistic under conditions requiring 
$p$ to diverge at some rates slower than $n$.
\citet{HjortMcKeagueVanKeilegom2009} established this limit for general estimating equations with \(p=o(n^{1/3})\).
\citet{ChenPengQin2009} obtained a faster growth rate, \(p=o\{n^{1/2-1/(8k)}\}\), and further argued that \(p=o(n^{1/2})\) is likely to be the best possible growth rate for the asymptotic normality of the empirical log-likelihood ratio statistic, considering a structured high-dimensional mean model of the form
\begin{equation}
X=\Gamma Z+\mu, \label{eq1}
\end{equation}
where \(\Gamma\) is a \(p\times m\) matrix with \(m\ge p\), and \(k\ge3\) is associated with finite \(4k\)th moment assumptions on the latent vector \(Z\). 
\citet{LiuZouWang2013} extended the analysis to a more general multivariate mean model without requiring the linear structure in \eqref{eq1}, and established asymptotic normality of the empirical log-likelihood ratio statistic under their moment and regularity conditions when 
\(p=o\{n^{1/(2+4/q)}\}\), 
where \(q>8\) specifies the order of the assumed finite moments of \(X\). This rate approaches, but does not exceed, \(n^{1/2}\) as \(q\) increases.
When \(p\) is of the same order as \(n\) or grows faster than \(n\), 
modified empirical likelihood methods have been developed; see, for example,
\citet{ChenPanYangZhou2015},
\citet{LahiriMukhopadhyay2012},
\citet{ChangTangWu2018}, and
\citet{CuiLiYangZhou2020}.
Such dimensional regimes, however, are beyond the scope of the
present paper.

Parametric likelihood theory has also been studied in growing dimensions. \citet{Portnoy1988} established a Gaussian limit for the standardized likelihood ratio statistic in regular exponential families under the condition \(p=o(n^{2/3})\). This allows faster dimensional growth than the rates established for the empirical log-likelihood ratio statistic \citep{HjortMcKeagueVanKeilegom2009,ChenPengQin2009,LiuZouWang2013}, although the models and assumptions differ. A natural question is whether a similar Gaussian limit can be established for the empirical log-likelihood ratio statistic when \(p\) grows at a rate approaching \(n^{2/3}\).

In this paper, we establish a Gaussian limit for the standardized empirical log-likelihood ratio statistic based on general estimating equations under an improved dimensional growth condition. Denote \(L_n(\theta_0)\) the empirical log-likelihood ratio statistic at the null value \(\theta_0\). We prove that
\[
\frac{L_n(\theta_0)-p}{(2p)^{1/2}}
\xrightarrow{d}N(0,1)
\]
under uniform directional sub-Gaussianity of the standardized
estimating functions and other regularity conditions, provided that
\[
p\to\infty,
\qquad
\frac{p^3(\log n)^2}{n^2}\to0.
\]
This dimensional growth condition is equivalent to
\(p=o\{n^{2/3}/(\log n)^{2/3}\}\), allowing \(p\) to grow
faster than \(n^{1/2}\) and approaching the
\(p=o(n^{2/3})\) rate established by \citet{Portnoy1988},
up to a logarithmic factor.

The growth rate \(p=o(n^{1/2})\) was suggested by \citet{ChenPengQin2009} as a possible best rate, based on a covariance convergence requirement in their analysis. Their results were established for a structured high-dimensional mean model under finite high-order moment assumptions, whereas our analysis assumes uniform directional sub-Gaussianity of the standardized estimating functions. The main technical difference is that our approach does not require Frobenius-norm consistency of the sample second-moment matrix. Instead, we directly control the self-normalization and nonlinear expansion errors using operator-norm concentration, leave-one-out arguments,
and Hoeffding decompositions that exploit stochastic cancellation.

\section{Model setup and assumptions}
\label{sec:setup}

Throughout the paper, the parameter dimension and the number of
estimating equations are both \(p=p_n\), which may increase with
the sample size \(n\). Denote \(\|a\|_2\) the Euclidean norm of 
a vector \(a\); \(\|A\|_{\mathrm{op}}\) the operator norm of a matrix \(A\);
\(\|A\|_{\mathrm{F}}\) the Frobenius norm of \(A\); \(\mathbb{E}\)
the expectation operator; \(\|W\|_{\psi_2}
=\inf\{t>0:\mathbb E\exp(W^2/t^2)\leq2\}\) the sub-Gaussian norm for a real-valued random variable \(W\); \(\lambda_{\min}(A)\) the smallest eigenvalue of \(A\); \(I_p\) the \(p\times p\) identity matrix;
\(N(0,1)\) the standard normal distribution; \(\lfloor r\rfloor\) the greatest
integer not exceeding \(r\in\mathbb{R}\).

For each \(n\), let \(Z_1,\ldots,Z_n\) be independent and
identically distributed observations taking values in a measurable
space \(\mathcal Z\). Consider a parameter
\(\theta\in\Theta\subseteq\mathbb R^p\) and a known measurable
estimating function
\[
g:\mathcal Z\times\Theta\longrightarrow\mathbb R^p.
\]
Under the null hypothesis \(H_0:\theta=\theta_0\), assume that
\begin{equation}
	\mathbb E\{g(Z_i,\theta_0)\}=0.
	\label{eq:moment-condition}
\end{equation}
Write \(g_i=g(Z_i,\theta_0)\). The EL ratio
for \(H_0\) is
\begin{equation}
	R_n(\theta_0)
	=
	\max\left\{
	\prod_{i=1}^n(n\pi_i):
	\pi_i\geq0,\ 
	\sum_{i=1}^n\pi_i=1,\ 
	\sum_{i=1}^n\pi_i g_i=0
	\right\}.
	\label{eq:empirical-likelihood}
\end{equation}
The log EL ratio statistic is
\(L_n(\theta_0)=-2\log R_n(\theta_0)\).
If the constraints are infeasible, set
\(R_n(\theta_0)=0\) and \(L_n(\theta_0)=\infty\).

Let
$\mathcal{E}_n
=
\left\{
0\in\operatorname{int}
\operatorname{conv}(g_1,\ldots,g_n)
\right\}$ denote the feasibility event, 
where $\operatorname{conv}$ denotes the convex hull and $\operatorname{int}$ the interior in $\mathbb R^p$. 
On \(\mathcal E_n\), the maximizing weights are strictly positive.
Applying the method of Lagrange multipliers to the optimization problem in \eqref{eq:empirical-likelihood} yields
\[
\widehat\pi_i=\frac{1}{n(1+\eta^{\mathrm T} g_i)},
\qquad i=1,\ldots,n,
\]
where the Lagrange multiplier \(\eta\in\mathbb R^p\) satisfies
\[
\frac1n\sum_{i=1}^n\frac{g_i}{1+\eta^{\mathrm T} g_i}=0,
\qquad
1+\eta^{\mathrm T} g_i>0,\quad i=1,\ldots,n.
\]
Substituting these weights into \eqref{eq:empirical-likelihood} gives
\[
L_n(\theta_0)=2\sum_{i=1}^n\log(1+\eta^{\mathrm T} g_i).
\]

Since \(\mathbb E(g_i)=0\), define the covariance matrix
\[
\Omega_p=\mathbb E(g_i g_i^{\mathrm T}).
\]
Assuming that \(\Omega_p\) is positive definite, define the standardized estimating functions
\begin{equation}
s_i=\Omega_p^{-1/2}g_i,
\qquad
\mathbb E(s_i)=0,
\qquad
\mathbb E(s_i s_i^{\mathrm T})=I_p.
\label{eq:standardized-score}
\end{equation}

On \(\mathcal E_n\), let \(\lambda=\Omega_p^{1/2}\eta\).
Since \(g_i=\Omega_p^{1/2}s_i\), it follows that
\(\eta^{\mathrm T} g_i=\lambda^{\mathrm T} s_i\), and the log EL ratio statistic is given by
\begin{equation}
	L_n(\theta_0)
	=
	2\sum_{i=1}^n\log(1+\lambda^{\mathrm T} s_i),
	\label{eq:standardized-log-el}
\end{equation}
where the Lagrange multiplier \(\lambda\) satisfies
\begin{equation}
	\frac{1}{n}\sum_{i=1}^n
	\frac{s_i}{1+\lambda^{\mathrm T} s_i}=0,
	\qquad
	1+\lambda^{\mathrm T} s_i>0,\quad i=1,\ldots,n.
	\label{eq:standardized-el}
\end{equation}

We impose the following conditions, with all constants independent
of \(n\) and \(p\).

\begin{enumerate}
	\renewcommand{\theenumi}{(A\arabic{enumi})}
	\renewcommand{\labelenumi}{\theenumi}
	
	\item\label{ass:sampling}
	For each \(n\), the observations \(Z_1,\ldots,Z_n\) are
	independent and identically distributed, and the estimating
	functions \(g_i=g(Z_i,\theta_0)\) satisfy
	\(\mathbb E(g_i)=0\).
	
	\item\label{ass:covariance}
    For each \(n\), the covariance matrix \(\Omega_p\) exists and satisfies
    \(\lambda_{\min}(\Omega_p)>0\).
	
	\item\label{ass:subgaussian}
	There exists a constant \(K<\infty\) such that
	\(\sup_{\|u\|_2=1}\|u^{\mathrm T} s_i\|_{\psi_2}\leq K\)
	for all sufficiently large \(n\).
	
	\item\label{ass:dimension}
	As \(n\to\infty\), \(p=p_n\to\infty\) and
	\(p^3(\log n)^2/n^2\to0\).
	
\end{enumerate}

Condition~\ref{ass:sampling} imposes an unconditional moment restriction under the null hypothesis without specifying a parametric distribution, while Condition~\ref{ass:covariance} ensures nondegeneracy of \(\Omega_p\) and permits standardization of the estimating functions.

Condition~\ref{ass:subgaussian} provides uniform directional tail and moment bounds for controlling the multiplier projections and expansion errors. It imposes stronger tail control than the finite-order moment assumptions in \citet{ChenPengQin2009} and \citet{LiuZouWang2013}.

Condition~\ref{ass:dimension} specifies a dimensional growth condition for asymptotic normality. In particular, it implies \(p/n\to0\), which, together with
Conditions~\ref{ass:sampling}--\ref{ass:subgaussian},
ensures that the sample second-moment matrix is
nonsingular with probability tending to one.
The full dimension condition makes the EL approximation
errors negligible on the \(p^{1/2}\) scale.

The following lemma establishes feasibility of the EL constraints.

\begin{lemma}[Empirical likelihood feasibility]
	\label{lem:feasibility}
	Under conditions~\ref{ass:sampling}--\ref{ass:dimension},
	\[
	\mathbb P(\mathcal E_n)\longrightarrow1.
	\]
	Consequently, with probability tending to one,
	\(L_n(\theta_0)\) is finite and the multiplier representation
	in \eqref{eq:standardized-el} holds.
\end{lemma}

Since \(g_i=\Omega_p^{1/2}s_i\) and \(\Omega_p^{1/2}\) is nonsingular, the transformation preserves convex hull interiors and fixes the origin. Thus, \(\mathcal E_n\) is equivalent to $
\{0\in\operatorname{int}\operatorname{conv}(s_1,\ldots,s_n)\}.$ The complete proof of Lemma~\ref{lem:feasibility}
is given in Subsection~B.2 of the Supplementary Material.

\section{Main results}
\label{sec:main-results} 

Throughout this section, Conditions~\ref{ass:sampling}--
\ref{ass:dimension} are imposed. Define
\[
\bar s=\frac1n\sum_{i=1}^n s_i,
\qquad
S_n=\frac1n\sum_{i=1}^n s_i s_i^{\mathrm T}.
\]

\begin{lemma}[Concentration of the sample second-moment matrix]
	\label{lem:sample-second-moment}
	\[
	\|S_n-I_p\|_{\mathrm{op}}
	=
	O_p\left((p/n)^{1/2}+\frac pn\right)
	=
	o_p(1).
	\]
	Consequently, \(S_n\) is nonsingular with probability
	tending to one.
\end{lemma}

This follows from Lemma~A.2 in Subsection~A.3 of the
Supplementary Material.

To bound the Lagrange multiplier \(\lambda\), we linearize
\eqref{eq:standardized-el} at \(\lambda=0\) to obtain
\(S_n\lambda=\bar s\). On the event that \(S_n\) is nonsingular,
the solution to the linearized equation is
\[
\lambda_2=S_n^{-1}\bar s.
\]
For definiteness, set \(\lambda=0\) outside
\(\mathcal E_n\) and \(\lambda_2=0\) whenever
\(S_n\) is singular.
The following proposition establishes the localization
of the exact multiplier and controls its approximation error
  \(\|\lambda-\lambda_2\|_2\).

\begin{proposition}[Lagrange multiplier bounds]
	\label{prop:lambda-expansion}
	With probability tending to one, \(S_n\) is nonsingular and the
	EL multiplier equation
	\[
	\frac1n\sum_{i=1}^n
	\frac{s_i}{1+\lambda^{\mathrm T} s_i}=0
	\]
	has a unique solution satisfying
	\(1+\lambda^{\mathrm T} s_i>0\) for every \(i\). Moreover,
	\begin{equation}
		\begin{aligned}
			\|\lambda\|_2
			&=O_p\left((p/n)^{1/2}\right),\\
			\|\lambda-\lambda_2\|_2
			&=O_p\left(\frac{p(\log n)^{1/2}}n\right),\\
			\max_{1\leq i\leq n}|\lambda^{\mathrm T} s_i|
			&=O_p\left((p\log n/n)^{1/2}\right)
			=o_p(1).
		\end{aligned}
		\label{eq:lambda-main-rates}
	\end{equation}
	In addition,
	\[
	\max_{1\leq i\leq n}|\lambda_2^{\mathrm T} s_i|
	=
	O_p\left((p\log n/n)^{1/2}\right)
	=o_p(1).
	\]
\end{proposition}

 The uniform bounds justify a Taylor expansion of the log EL ratio statistic over all observations. The proof is given in Subsection~B.4 of the Supplementary
Material, using the bounds established in Subsections~A.4,
B.1, and B.3.

Using the linearized multiplier \(\lambda_2\), define the
quadratic and cubic terms
\begin{equation}
    Q_n=n\lambda_2^{\mathrm T} S_n\lambda_2,
    \qquad
    C_n=\frac23\sum_{i=1}^n(\lambda_2^{\mathrm T} s_i)^3.
    \label{eq:expansion-components}
\end{equation}
On the event that \(S_n\) is nonsingular,
\(Q_n=n\bar s^{\mathrm T} S_n^{-1}\bar s\).
The following theorem gives an expansion of $L_n(\theta_0)$
in terms of \(Q_n\) and \(C_n\).

\begin{theorem}[Third-order expansion]
    \label{thm:third-order-expansion}
    There exists a sequence of random variables
    \(r_n=o_p(p^{1/2})\) such that, on \(\mathcal E_n\),
    \begin{equation}
        L_n(\theta_0)=Q_n+C_n+r_n.
        \label{eq:third-order-expansion}
    \end{equation}
\end{theorem}

The expansion does not imply that the remainder is of smaller
order than \(C_n\).
 The proof is given in Appendix~C of the Supplementary Material.

The following lemma establishes asymptotic normality of
\(Q_n\) and shows that \(C_n\) is negligible on the
\(p^{1/2}\) scale.

\begin{lemma}[Limits of the expansion components]
	\label{lem:component-limits}
	The expansion components satisfy
	\begin{equation}
		\frac{Q_n-p}{(2p)^{1/2}}
		\xrightarrow{d}N(0,1),
		\qquad
		\frac{C_n}{p^{1/2}}
		\xrightarrow{p}0.
		\label{eq:component-limits}
	\end{equation}
\end{lemma}

The proof is given in Steps~1--3 of Appendix~D
of the Supplementary Material. Together with Theorem~\ref{thm:third-order-expansion},
these limits yield the main distributional result.

\begin{theorem}[Gaussian limit]
	\label{thm:gaussian-limit}
	The log EL ratio statistic satisfies
	\begin{equation}
		\frac{L_n(\theta_0)-p}{(2p)^{1/2}}
		\xrightarrow{d}N(0,1).
		\label{eq:uncorrected-limit}
	\end{equation}
\end{theorem}

Since \(\mathbb P(\mathcal E_n)\to1\) by
Lemma~\ref{lem:feasibility}, the conclusion follows
from Theorem~\ref{thm:third-order-expansion} and
Lemma~\ref{lem:component-limits} by Slutsky's theorem;
see Step~4 of Appendix~D of the Supplementary Material.

\section{Numerical studies}
\label{sec:numerical-studies}

We examine the finite-sample accuracy of the Gaussian
approximation in a logistic regression setting. For each
configuration, we generate independent observations
\((X_i,Y_i)\) (\(i=1,\ldots,n\)). Let
\(U_i=(U_{i1},\ldots,U_{ip})^{\mathrm T}\) have independent and
identically distributed coordinates drawn from one of the
following distributions:
\[
    (a)\quad U_{ij}\sim N(0,1),
    \qquad
    (b)\quad U_{ij}\sim 0.9N(0,0.5)+0.1N(0,5.5).
\]
Both distributions have mean zero and variance one,
with the Gaussian mixture having thicker tails than the standard normal
distribution while remaining sub-Gaussian. Set
\[
    X_i=A_pU_i,
    \qquad
    A_pA_p^{\mathrm T}=\Sigma_p,
    \qquad
    (\Sigma_p)_{jk}=0.5^{|j-k|},
\]
where \(A_p\) is the lower triangular Cholesky factor
of \(\Sigma_p\). Conditional on \(X_i\), generate
\[
    Y_i\mid X_i\sim
    \operatorname{Bernoulli}\{\mu_i(\beta_0)\},
    \qquad
    \mu_i(\beta)=
    \frac{\exp(X_i^{\mathrm T}\beta)}
    {1+\exp(X_i^{\mathrm T}\beta)},
\]
where \(\beta_0=0.5e_1\) and \(e_1\) is the first
coordinate vector in \(\mathbb R^p\). This choice ensures
that \(\operatorname{var}(X_i^{\mathrm T}\beta_0)=0.25\)
for every \(p\) under both distributions. The empirical likelihood ratio statistic is constructed from the
logistic estimating functions
\(g_i(\beta)=X_i\{Y_i-\mu_i(\beta)\}\).

We consider two dimensional growth settings:
\[
    \text{(i)}\quad p=\lfloor0.2n^{0.65}\rfloor,
    \qquad
    \text{(ii)}\quad p=\lfloor0.2n^{0.75}\rfloor.
\]
For \(n=100,500,2000,5000,10000\), the corresponding
dimensions are \(p=3,11,27,50,79\) in setting~(i)
and \(p=6,21,59,118,200\) in setting~(ii).
Setting~(i) satisfies the dimensional growth condition
in Theorem~\ref{thm:gaussian-limit}, whereas setting~(ii)
lies outside the regime covered by the theorem.
Each configuration is based on \(B=2000\) independent
Monte Carlo replications. All replications passed the
numerical checks for the empirical likelihood solver.

For each configuration, we compare the simulated
distribution of
\[
    T_{n,L}=\frac{L_n(\beta_0)-p}{(2p)^{1/2}}
\]
with the standard normal distribution. To quantify
the accuracy of the Gaussian approximation, define
\[
    \widehat F_{n,p}(t)
    =
    \frac1B\sum_{j=1}^B
    \mathbf 1\{T_{n,L}^{(j)}\leq t\},
    \qquad
    \widehat D_{n,p}
    =
    \sup_{t\in\mathbb R}
    \left|\widehat F_{n,p}(t)-\Phi(t)\right|,
\]
where \(T_{n,L}^{(j)}\) is the value of \(T_{n,L}\)
from the \(j\)th replication and \(\Phi\) is the
standard normal distribution function.

\begin{figure}[!htbp]
    \centering
    \includegraphics[width=\linewidth]
        {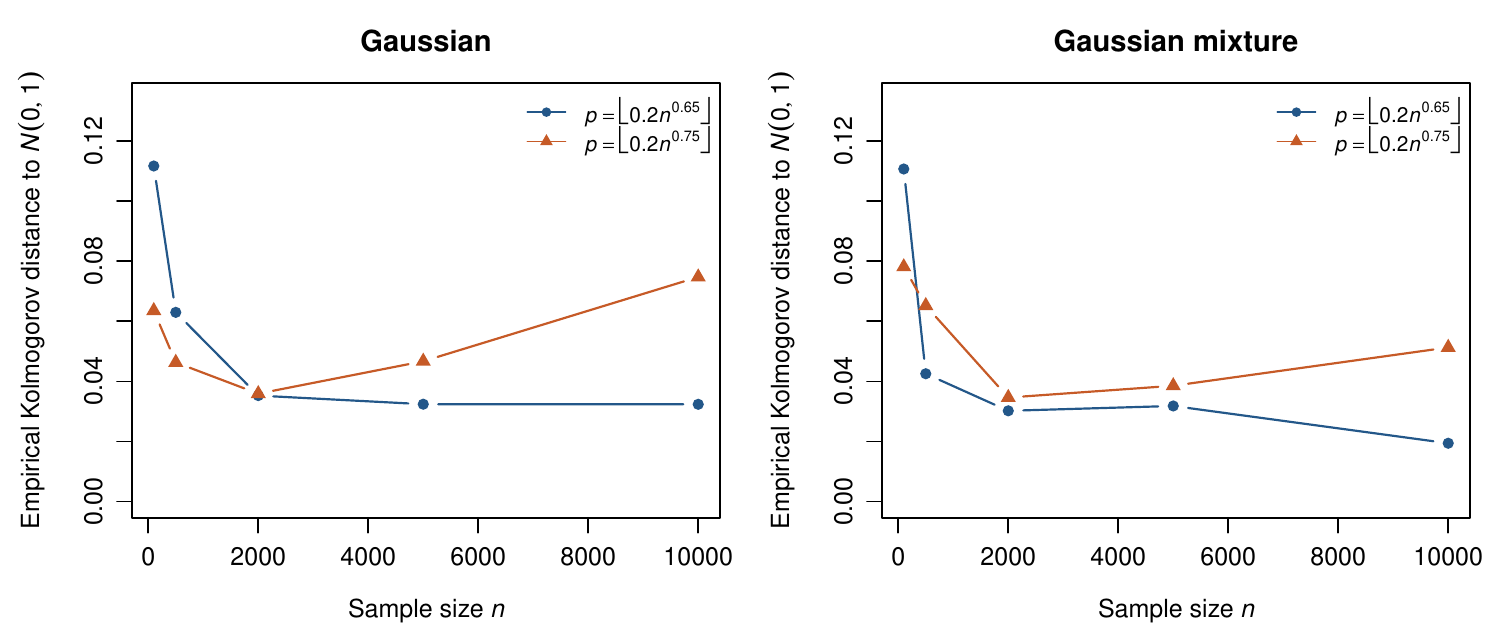}
    \caption{Empirical Kolmogorov distances between the
    simulated distribution of the standardized log
    empirical likelihood ratio statistic and the standard
    normal distribution. The left and right panels
    correspond to Gaussian and Gaussian mixture covariates,
    respectively. Lines with circles and triangles
    correspond to \(p=\lfloor0.2n^{0.65}\rfloor\) and
    \(p=\lfloor0.2n^{0.75}\rfloor\), respectively.}
    \label{fig:exp1-kolmogorov}
    \par\smallskip
\end{figure}

Figure~\ref{fig:exp1-kolmogorov} shows that the empirical
Kolmogorov distance generally decreases with \(n\) under
setting~(i) for both covariate distributions, consistent
with the Gaussian limit established in
Theorem~\ref{thm:gaussian-limit}.
Under setting~(ii), the distance decreases up to
\(n=2000\) and then increases over the remaining
configurations. Small differences between configurations should be
interpreted with caution owing to Monte Carlo variability.

Normal quantile--quantile plots are provided in Appendix~F of the
Supplementary Material. Under setting~(ii), the plots
show systematic upward deviations from the reference
line at larger sample sizes for both covariate
distributions.

\FloatBarrier

\section*{Declaration of the use of generative AI and AI-assisted technologies}
During the preparation of this work, the authors used ChatGPT (GPT-6.2, OpenAI) to assist with copyediting, proofreading, language editing and manuscript formatting. After using this tool, the authors reviewed and edited
the content as necessary and take full responsibility for the content of the publication.

\section*{Acknowledgement}
The authors contributed equally to this work. This research was partially funded by the Basic Research Program of Jiangsu (Grant No. BK20250825) and the Natural Science Foundation of the Jiangsu Higher Education Institutions of China (Grant No. 24KJB110024).

\section*{Supplementary material}

The Supplementary Material includes auxiliary technical
results, complete proofs of the theoretical results in
the main paper, and additional normal quantile--quantile
plots. The R code for reproducing the simulation results
is available at
\url{https://github.com/libaixu-1002/HEL}.

\bibliographystyle{plainnat}
\bibliography{paper-ref}

\end{document}